\documentclass[11pt]{article}
\usepackage{amsmath,amssymb,amsthm,amsfonts}
\usepackage{cite}
\usepackage{etoolbox}
\apptocmd{\thebibliography}{\setlength{\itemsep}{1pt}\setlength{\parsep}{0pt}}{}{}
\usepackage[hidelinks]{hyperref}
\allowdisplaybreaks[4]
\newtheorem{theorem}{Theorem}[section]
\newtheorem{lemma}[theorem]{Lemma}
\newtheorem{proposition}[theorem]{Proposition}
\newtheorem{corollary}[theorem]{Corollary}
\theoremstyle{remark}
\newtheorem{remark}{Remark}[section]
\theoremstyle{plain}
\numberwithin{equation}{section}
\makeatletter
\renewenvironment{proof}[1][\proofname]{\par
  \pushQED{\qed}\normalfont\topsep6\p@\@plus6\p@\relax
  \trivlist\item[\hskip\labelsep\normalfont\bfseries #1\@addpunct{.}]\ignorespaces
}{\popQED\endtrivlist\@endpefalse}
\makeatother
\newcommand{\R}{\mathbb R}
\newcommand{\Tr}{\operatorname{Tr}}
\newcommand{\norm}[1]{\bigl\lVert#1\bigr\rVert}

\begin{document}
\title{Nonuniqueness for Monostable Elliptic Equations
in the Complement of Two Balls\thanks {This work is supported by NSFC (No.12471107) }}

\author{ Wei Ji\thanks{School of Mathematics and Statistics, and  Key Laboratory of Nonlinear Analysis $\&$ 
Applications (Ministry of Education), Central China Normal University, P.O. Box 71010, Wuhan 430079, P. R. China. 
Email: \texttt{jiwei2020@amss.ac.cn}. }
,\, Wei Shuai \thanks{School of Mathematics and Statistics \& Key Laboratory of Nonlinear Analysis and Applications 
(Ministry of Education), 
Central China Normal University, Wuhan 430079, P. R. China. Email: \texttt{wshuai@ccnu.edu.cn}}
}
\date{}

\smallbreak\maketitle
\begin{abstract}
We study the uniqueness of positive bounded solutions
for $-\Delta u=f(u)$ with homogeneous Dirichlet boundary conditions
in the complement of two balls in $\R^N$.
For a monostable nonlinearity $f$ satisfying
$\sup_{0<s\le1}2F(s)/s^2>f'(0)$, where
$F(s)=\int_0^s f(t)\,dt$, we construct two distinct
positive bounded solutions
in the complement of a pair of equal balls
in each dimension $N\ge2$,
whereas uniqueness holds after sufficiently large simultaneous
dilations of the balls.
Our results address an open question of
[H.~Berestycki and C.~Graham, ARMA, 2026]
on the uniqueness of positive bounded solutions for this problem
 and its dependence on the balls' radii and separation.
\end{abstract}

\vskip 0.05truein

nonuniqueness.

\vskip 0.2truein
\section{Introduction}\label{intro}
In this paper, we study the uniqueness of positive bounded
solutions for the following monostable Dirichlet problem:
\begin{equation}\label{problem}
 \begin{cases}
 -\Delta u=f(u)\,\ \ \text{in}\ \ \Omega,\\
 u=0\,\ \ \text{on}\ \ \partial\Omega,
 \end{cases}
\end{equation}
where $N\ge2$ and $\Omega\subset\R^N$ is a domain.
Problem \eqref{problem} arises from the reaction--diffusion equation
\begin{equation}\label{parabolic}
 \partial_tu-\Delta u=f(u)
 \,\ \ \text{in}\ \ \Omega\times(0,+\infty),
\end{equation}
where $u$ denotes the population density in models of
population growth and spatial propagation
\cite{Fisher1937,KPP1991,AronsonWeinberger1975,AronsonWeinberger1978,Skellam1951,CantrellCosner2003}.
For stationary solutions $u$ of \eqref{parabolic}
satisfying $u=0$ on $\partial\Omega$,
the equation reduces to \eqref{problem}
since $\partial_tu=0$.

A positive bounded solution of \eqref{problem}
is a function
$u\in C^2(\Omega)\cap C(\overline\Omega)\cap L^\infty(\Omega)$
satisfying \eqref{problem} 
and $u>0$ in $\Omega$.
When $\Omega$ is unbounded, we impose no additional condition
on $u(x)$ as $|x|\to+\infty$.
The existence and uniqueness of positive bounded solutions
for \eqref{problem} on unbounded domains have been studied
in \cite{BCN1997L,BG2022,BG2025,BG2026} and the references therein.
As in \cite[Section~1]{BG2026}, we suppose that the nonlinearity
$f:[0,+\infty)\to\R$ satisfies the following
monostable conditions:
\begin{equation}\label{monostable}
 \begin{gathered}
  f\in C^{1,\gamma}([0,+\infty))
  \ \ \text{for some}\ \ \gamma\in(0,1];\\
  f(0)=f(1)=0,\ \ f'(0)>0,\ \ f'(1)<0;\\
  f(s)>0\ \ \text{for any}\ \ 0<s<1,\ \
  f(s)<0\ \ \text{for any}\ \ s>1.
 \end{gathered}
\end{equation}
Our work concerns an open question of Berestycki and Graham
\cite[Section~8.5, Open Question~7(ii)]{BG2026}
on the uniqueness of positive bounded solutions
of \eqref{problem} in the complement of two disjoint balls in $\R^N$. 
More precisely, let
\begin{equation}\label{twoballs}
 \Omega=\R^N\setminus
 \bigl(\overline{B_1}\cup\overline{B_2}\bigr),
\end{equation}
where $B_1,B_2\subset\R^N$ are open balls satisfying
$\overline{B_1}\cap\overline{B_2}=\varnothing$.
Berestycki and Graham asked:\par\nopagebreak
\emph{Does \eqref{problem} admit a unique positive bounded
solution on $\Omega$ given by \eqref{twoballs}? Does the answer depend on the balls'
radii or separation?}\par

For general uniformly $C^{2,\gamma}$ domains $\Omega$,
Berestycki and Graham \cite[Theorem~1.1]{BG2026}
proved that \eqref{problem} admits a unique positive bounded
solution if $\R^N\setminus\Omega$ is compact
and star-shaped with respect to all points of a nonempty
open set contained in $\R^N\setminus\Omega$.
In particular, this theorem holds when
$\R^N\setminus\Omega$ is a closed ball.
Since $\overline{B_1}\cup\overline{B_2}$ is not star-shaped,
\cite[Theorem~1.1]{BG2026} does not apply to $\Omega$ given by \eqref{twoballs}.
For $\Omega$ given by \eqref{twoballs}, Berestycki and Graham
further noted in \cite[Section~8.5]{BG2026} that
\eqref{problem} admits a unique positive bounded solution
when $\operatorname{dist}(B_1,B_2)$ is sufficiently large.
However, it remained open whether \eqref{problem}
admits a unique positive bounded solution when
$\operatorname{dist}(B_1,B_2)$ is relatively small.
In \cite[Theorem~1.5]{BG2026}, they also established
the nonuniqueness of positive bounded solutions
for \eqref{problem} with a suitable nonlinearity and domain,
but their construction does not yield a counterexample
to uniqueness for \eqref{problem} on $\Omega$ given by \eqref{twoballs}.

Our results address this open question by constructing two distinct
positive bounded solutions of \eqref{problem} in the complement of a suitable
pair of equal balls in each dimension $N\ge2$.
Define for any $d>R>0$, 
\begin{equation}\label{domain}
 \Omega_{R,d}:=\R^N\setminus
 \bigl[\overline{B_R(de_1)}\cup\overline{B_R(-de_1)}\bigr],
\end{equation}
where $B_R(a)$ denotes the open ball of radius $R$ centered
at $a\in\R^N$ and $e_1=(1,0,\ldots,0)\in\R^N$.
The distance between the boundaries of the two balls is $2(d-R)$.
In addition to \eqref{monostable}, we assume that
\begin{equation}\label{criterion}
 \sup_{0<s\le1}\frac{2F(s)}{s^2}>f'(0),
\end{equation}
where $F(s):=\int_0^s f(t)\,dt$, $s\in[0,1]$.
Let
\begin{equation}\label{maximum}
 \Phi(s):=
 \begin{cases}
  f'(0),&s=0,\\
  \dfrac{2F(s)}{s^2},&0<s\le1,
 \end{cases}
 \ \ M:=\max_{s\in[0,1]}\Phi(s).
\end{equation}
It follows from \eqref{criterion} that $M>\Phi(0)=f'(0)>0$.
Since $\Phi\in C([0,1])$ and $\Phi'(1)=-4F(1)<0$,
it follows from \eqref{criterion} and \eqref{maximum} that
the maximum of $\Phi$ is attained in $(0,1)$.
Choose $A\in(0,1)$ such that 
\begin{equation}\label{A}
\Phi(A)=M, 
\end{equation}
and define
\begin{equation}\label{L}
 L:=\sqrt2\int_0^A\frac{ds}{\sqrt{F(A)-F(s)}}.
\end{equation}
Our main result is the following nonuniqueness theorem.

\begin{theorem}\label{main}
Suppose that $N\ge2$, $f$ satisfies \eqref{monostable} and \eqref{criterion}, 
and $L$ is defined by \eqref{L}.
Then
there exists $R_0=R_0(N)>0$ such that, 
for any $R\ge R_0$, 
equation \eqref{problem} with $\Omega=\Omega_{R,d}$ and $d=R+L/2$
admits at least two distinct positive bounded solutions $U,V$
satisfying $0<U,V<1$ in $\Omega_{R,d}$.
\end{theorem}

\begin{remark}
Theorem~\ref{main} shows that the monostable conditions
\eqref{monostable} do not ensure the uniqueness of positive
bounded solutions for \eqref{problem}
on $\Omega$ given by \eqref{twoballs},
even when $B_1,B_2$ have equal radii.
This gives a negative answer to the uniqueness question in
\cite[Section~8.5, Open Question~7(ii)]{BG2026}.
Moreover, we give an explicit radius threshold $R_0$
depending only on $f$ and $N$ in Section~\ref{proof}.
\end{remark}

For any $R\ge R_0$, with $d=R+L/2$ and $f$ fixed,
we deduce from Theorem~\ref{main} and
\cite[Theorem~1.2]{BG2026} that \eqref{problem}
admits at least two positive bounded solutions
on $\Omega_{R,d}$ but a unique positive bounded solution after sufficiently
large simultaneous dilations of the two balls.
This yields the following corollary.

\begin{corollary}\label{scale}
Suppose that $N\ge2$, $f$ satisfies \eqref{monostable} and \eqref{criterion},
$L$ is defined by \eqref{L} and $R_0$ is as in
Theorem~\ref{main}.
Then for any $R\ge R_0(N)$,
there exists $t_0=t_0(N,R)>1$ such that
equation
\eqref{problem} with $\Omega=\Omega_{tR,td}$ admits
at least two distinct positive bounded solutions
for $t=1$ and exactly one such solution for any $t\ge t_0$,
where $d=R+L/2$.
\end{corollary}
\begin{remark}
For any $t>0$, the two balls in $\R^N\setminus\Omega_{tR,td}$
have radius $tR$ and the distance between their boundaries
is $tL$, while $f$ and $d/R$ remain fixed.
Corollary~\ref{scale} shows that the uniqueness of positive
bounded solutions for \eqref{problem} changes under
the dilation $(R,L)\mapsto(tR,tL)$.
This answers the second question in
\cite[Section~8.5, Open Question~7(ii)]{BG2026}.
\end{remark}

The nonuniqueness result in Theorem~\ref{main} extends
to the complement of $m$ equal balls in $\mathbb R^N$ for each integer $m\ge2$.
Define for each integer $m\ge2$ and $d>R>0$,
\begin{equation}\label{multidomain}
 \Omega_m:=\R^N\setminus
 \bigcup_{j=1}^m\overline{B_R\bigl((2j-3)de_1\bigr)}.
\end{equation}
For each integer $j$ satisfying $1\le j\le m-1$,
we obtain from \eqref{multidomain} that the centers of
the $j$-th and $(j+1)$-th balls are
$(2j-3)de_1$ and $(2j-1)de_1$, respectively,
and the distance between their boundaries is $2(d-R)$.

\begin{corollary}\label{multiballs}
Suppose that $N\ge2$, $f$ satisfies \eqref{monostable} and \eqref{criterion},
$L$ is defined by \eqref{L} and $R_0=R_0(N)$ is defined
by \eqref{radius}.
Then for each integer $m\ge2$ and any $R\ge R_0(N)$,
equation
\eqref{problem} with $\Omega=\Omega_m$ and $d=R+L/2$
admits at least two distinct positive bounded solutions $U,V$
satisfying $0<U,V<1$ in $\Omega_m$.
\end{corollary}

On the other hand, the uniqueness of positive bounded
solutions for \eqref{problem} can be established
under stronger assumptions on $f$.
We say that $f$ satisfies the strong-KPP condition
if $s\mapsto f(s)/s$ is strictly decreasing on $(0,1]$
(see also 
\cite{BrezisOswald1986,Berestycki1981,Rabinowitz1971}).
The strong-KPP condition implies the KPP inequality
\begin{equation}\label{KPP}
 f(s)\le f'(0)s
 \ \ \text{for any}\ \ 0\le s\le1.
\end{equation}
Berestycki and Graham \cite{BG2025} studied the uniqueness
of positive bounded solutions for \eqref{problem}
on general uniformly $C^{2,\gamma}$ unbounded domains
when $f$ satisfies the strong-KPP condition and the domain
satisfies an additional spectral nondegeneracy condition.
They also constructed a nonlinearity $f$ satisfying \eqref{KPP}
such that \eqref{problem} admits multiple positive bounded
solutions on a bounded smooth domain
\cite[Proposition~1.4]{BG2025}. Note that
if $f$ satisfies the KPP inequality, integrating
\eqref{KPP} over $[0,s]$, we then obtain that
$2F(s)/s^2\le f'(0)$ for any $0<s\le1$.
Thus $f$ cannot satisfy both \eqref{criterion}
and \eqref{KPP}.

As an example of uniqueness and nonuniqueness of positive
bounded solutions for \eqref{problem}, we consider
the cubic reaction $f(s)=s(1-s)(1+as)$ on $[0,1]$.
This reaction has been used to study traveling fronts
\cite[Section~4]{HadelerRothe1975},
\cite[Section~1]{GarnierEtAl2012}
and spreading speeds \cite[Section~4.1]{FayePeltier2018}.
Define for any $a\ge0$,
\begin{equation}\label{f}
 f_a(s):=
 \begin{cases}
  s(1-s)(1+as),&0\le s\le1,\\
  -\dfrac{(1+a)(s-1)}s,&s>1.
 \end{cases}
\end{equation}
It follows from \eqref{f} that
$f_a\in C^{1,1}([0,+\infty))$ and satisfies
\eqref{monostable} with $\gamma=1$.
For $F_a(s):=\int_0^s f_a(t)\,dt$,
we further obtain from \eqref{f} that
\begin{equation}\label{Fformula}
 \frac{2F_a(s)}{s^2}
 =1+\frac{2(a-1)}3s-\frac a2s^2
 \ \ \text{for any}\ \ 0<s\le1.
\end{equation}

If $0\le a\le1$, then $s\mapsto f_a(s)/s$ is strictly
decreasing on $(0,1]$, so $f_a$ satisfies the strong-KPP condition.
We then deduce from \cite[Theorems~1.1 and~1.5]{BG2025}
that \eqref{problem} with $f=f_a$ and $\Omega=\Omega_{R,d}$
admits a unique positive bounded solution
for any $N\ge2$ and $d>R>0$.

If $a>1$, we deduce from \eqref{Fformula} that
\[
 \max_{0<s\le1}\frac{2F_a(s)}{s^2}
 =1+\frac{2(a-1)^2}{9a}>1=f_a'(0),
\]
where the maximum is attained at
$s=2(a-1)/(3a)\in(0,1)$.
Thus $f_a$ satisfies \eqref{criterion}.
Denote by $L_a$ the value of $L$ in \eqref{L}
corresponding to $f=f_a$.
It follows from Theorem~\ref{main} that,
for any $N\ge2$, there exists $R_0=R_0(a,N)>0$ such that
\eqref{problem} with $f=f_a$ and
$\Omega=\Omega_{R,R+L_a/2}$ admits at least two distinct
positive bounded solutions for any $R\ge R_0$.

The proof of Theorem~\ref{main} is divided into the following three steps.
As the first step, we construct a positive bounded 
solution $U$ of \eqref{problem} by the subsolution and
supersolution method \cite{Sattinger1972,Amann1976}.
For this purpose, we construct an even positive solution $q$
of $-q''=f(q)$ on $(-L/2,L/2)$ satisfying $q(0)=A$
and $q(\pm L/2)=0$, and prove that $L<\pi/\sqrt M$ and
$\int_{-L/2}^{L/2}q(x)^2\,dx\ge A^2L/3$,
see \cite{Schaaf1990} for related results on positive solutions
of second-order boundary value problems.
We extend $q(x)$ by zero to $\R$ and define
$Q(x,y):=q(x)$ in $\Omega_{R,d}\subset\R\times\R^{N-1}$.
Thus $Q$ is a weak subsolution of \eqref{problem}
and vanishes on $\partial\Omega_{R,d}$.
Applying the monotone iteration method, we then obtain a positive bounded 
solution $U$ of \eqref{problem}
satisfying $0<U<1$ and $U\ge Q$ in $\Omega_{R,d}$.

The second step of proving Theorem~\ref{main} is
to construct a positive bounded solution $V$ of \eqref{problem}
by minimizing the energy
\[
 J(v):=\int_{\Omega_{R,d}}
 \bigl[\tfrac12|\nabla v|^2+F(1)-F(v)\bigr]\,dx\,dy
\]
among functions satisfying $v-1\in H^1(\Omega_{R,d})$,
$\Tr v=0$ on $\partial\Omega_{R,d}$ and $0\le v\le1$
almost everywhere in $\Omega_{R,d}$,
where $\Tr$ denotes the boundary trace.
Since there exist $c_1,c_2>0$ such that
$c_1(1-s)^2\le F(1)-F(s)\le c_2(1-s)^2$
for any $s\in[0,1]$,
we obtain a global minimizer $V$ of $J$.
We further prove that $V$ is a positive bounded solution
of \eqref{problem} satisfying $0<V<1$ in $\Omega_{R,d}$.

As the last step of proving Theorem~\ref{main},
we prove that $U\ne V$ for any $R\ge R_0$.
Since $U\ge Q$ in $\Omega_{R,d}$, it suffices to prove that
$V<Q$ at some point of $\Omega_{R,d}$.
On the contrary, suppose $V\ge Q$ in $\Omega_{R,d}$.
We construct a function $\widehat V$ such that
$\widehat V-1\in H^1(\Omega_{R,d})$,
$\Tr\widehat V=0$ on $\partial\Omega_{R,d}$,
$0\le\widehat V\le V$ in $\Omega_{R,d}$,
and $\widehat V=V$ outside a bounded region between the balls.
Using the Poincar\'e inequality and the fact that $L<\pi/\sqrt M$,
we then obtain that $J(\widehat V)<J(V)$ for any $R\ge R_0$,
where $R_0=R_0(N)>0$ is as in Theorem~\ref{main}.
This however contradicts the fact that $V$ is a global minimizer of $J$.
Thus $V<Q\le U$ at some point of $\Omega_{R,d}$,
and hence $U\ne V$.

The paper is organized as follows.
In Section~\ref{prelim}, we construct $U$ by the subsolution
and supersolution method.
Section~\ref{solutions} is devoted to the construction of $V$
by energy minimization.
In Section~\ref{proof}, we complete the proof of
Theorem~\ref{main} by an energy comparison and then prove
Corollaries~\ref{scale} and \ref{multiballs}.

\section{Construction by subsolutions and supersolutions}\label{prelim}

Recall that $\Phi,M$ are defined by \eqref{maximum},
$A\in(0,1)$ satisfies $\Phi(A)=M$, and $L$ is defined
by \eqref{L}.
The main purpose of this section is to construct a positive bounded
solution of \eqref{problem} by the subsolution
and supersolution method for any $R>0$ with $d=R+L/2$.
We first construct a positive solution $q(x)$ of $-q''=f(q)$
on $(-L/2,L/2)$ with zero boundary values and establish
an upper bound for $L$ and a lower bound for
$\int_{-L/2}^{L/2}q(x)^2\,dx$.

\begin{lemma}\label{profile}
Suppose that $f$ satisfies \eqref{monostable} and \eqref{criterion},
$M,A,L$ are as in \eqref{maximum}--\eqref{L},
$h=L/2$ and $I=(-h,h)$.
Then $0<L<\pi/\sqrt M$, and there exists an even function
$q\in C^2([-h,h])$ such that
\begin{equation}\label{q}
 -q''=f(q),\ \ 0<q\le A\,\ \ \text{in}\ \ I;
 \ \ q(-h)=q(h)=0,\ \ q(0)=A;
\end{equation}
and
\begin{equation}\label{qmass}
 \int_Iq(x)^2\,dx\ge\frac{A^2L}{3}.
\end{equation}
\end{lemma}

\begin{proof}
We obtain from \eqref{maximum} and \eqref{A} that
\begin{equation}\label{Fbound}
 F(A)=\frac{MA^2}{2},\ \
 F(s)\le\frac{Ms^2}{2}
 \ \ \text{for any}\ \ s\in[0,1],
\end{equation}
where $F(s)=\int_0^s f(t)\,dt$ for any $s\in[0,1]$.
It follows from \eqref{monostable}, \eqref{criterion}
and \eqref{maximum} that $\Phi$ is continuous at $0$
and $\Phi(0)=f'(0)<M$.
Thus we can choose $\delta\in(0,A)$ such that
$\Phi(s)<M$ for any $s\in[0,\delta]$.
We then deduce from \eqref{Fbound} that
\begin{equation}\label{Fcompare}
 F(A)-F(s)\ge\frac M2(A^2-s^2)
 \ \ \text{for any}\ \ s\in[0,A],
\end{equation}
and the inequality is strict for any $0<s<\delta$.
Using the strict inequality in \eqref{Fcompare} on $(0,\delta)$,
we then derive from \eqref{L} that
\begin{equation}\label{Lbound}
 0<L<\frac2{\sqrt M}\int_0^A
 \frac{ds}{\sqrt{A^2-s^2}}
 =\frac\pi{\sqrt M}.
\end{equation}
This proves that $0<L<\pi/\sqrt M$.

Since $f$ is locally Lipschitz on $(0,+\infty)$ and $A>0$,
the initial conditions $q(0)=A$ and $q'(0)=0$ determine
a unique local solution $q$ of $-q''=f(q)$.
Applying the ODE continuation theorem, we can extend $q(x)$
to its maximal interval of existence $[0,T)$,
where $T\in(0,+\infty]$.
Define
\begin{equation}\label{tau}
 \tau:=\sup\bigl\{t\in(0,T):q>0
 \,\ \ \text{on}\ \ [0,t)\bigr\}.
\end{equation}
Thus, $q$ satisfies
\begin{equation}\label{qinit}
 \begin{cases}
  -q''=f(q)\,\ \ \text{in}\ \ (0,\tau),\\
  q(0)=A,\ \ q'(0)=0.
 \end{cases}
\end{equation}
Since $q''(0)=-f(A)<0$ and $f(s)>0$ for any $0<s\le A$,
we have
\[
 0<q(x)<A,\ \ q'(x)<0,\ \ q''(x)<0
 \ \ \text{for any}\ \ 0<x<\tau.
\]
Multiplying the differential equation in \eqref{qinit}
by $q'$ and integrating from $0$ to $x$,
we then obtain that
\begin{equation}\label{qenergy}
 \frac12|q'(x)|^2+F(q(x))=F(A)
 \ \ \text{for any}\ \ 0\le x<\tau.
\end{equation}
Since $q'<0$ on $(0,\tau)$,
we deduce from \eqref{qenergy} that
\[
 q'(x)=-\sqrt{2\bigl[F(A)-F(q(x))\bigr]}
 \ \ \text{for any}\ \ 0<x<\tau.
\]
Integrating the following identity
\[
 -\frac{q'(t)}{\sqrt{2[F(A)-F(q(t))]}}=1, 
 \ \  t\in (0, \tau)
\]
over $(0,x)$ and using the fact that $q(0)=A$, we thus obtain that
\begin{equation}\label{qintegral}
 x=\frac1{\sqrt2}\int_{q(x)}^A
 \frac{ds}{\sqrt{F(A)-F(s)}}
 \ \ \text{for any}\ \ 0<x<\tau.
\end{equation}
The integral in \eqref{L} is finite since
$F(A)-F(s)\sim f(A)(A-s)$ as $s\nearrow A$ and $f(A)>0$.
It then follows from \eqref{L} and \eqref{qintegral} that
$x<h$ for any $0<x<\tau$, and hence $0<\tau\le h<+\infty$.

We further deduce from \eqref{qenergy} that
\[
|q'(x)|\le\sqrt{2F(A)}\ \ \text{for any}\ \ 0\le x<\tau.
\]
Since $q(x)$ is decreasing and satisfies $0<q(x)\le A$
on $[0,\tau)$, the limit of $q(x)$ as $x\nearrow\tau$
exists and is nonnegative.
If $\lim_{x\nearrow\tau}q(x)>0$,
we deduce from the ODE continuation theorem that $\tau<T$.
Since $q$ is continuous at $\tau$ and $q(\tau)>0$,
we can choose $\varepsilon\in(0,T-\tau)$ such that
$q>0$ on $[0,\tau+\varepsilon)$,
which however contradicts \eqref{tau}.
We therefore have $q(x)\to0$ as $x\nearrow\tau$.
Setting $x\nearrow\tau$ in \eqref{qintegral},
we then obtain from \eqref{L} that
\[
 \tau=\frac1{\sqrt2}\int_0^A
 \frac{ds}{\sqrt{F(A)-F(s)}}=h.
\]
Define $q(h):=\lim_{x\nearrow h}q(x)=0$.
Since $q'<0$ on $(0,h)$,
we deduce from \eqref{qinit} and \eqref{qenergy} that
\[
 q'(x)\to-\sqrt{2F(A)},\ \ q''(x)\to0
 \ \ \text{as}\ \ x\nearrow h.
\]
Thus $q\in C^2([0,h])$.
Extend $q(x)$ to $[-h,h]$ by $q(-x)=q(x)$
for any $0\le x\le h$.
Since $q'(0)=0$ and $q''$ is continuous on $[0,h]$,
we conclude that $q\in C^2([-h,h])$.
Moreover, $q(0)=A$ and $h$ is the first positive
zero point of $q$.
This proves \eqref{q}.

Since $q''<0$ on $I$, we have
$q(x)\ge A(1-|x|/h)$ for any $|x|\le h$.
Integrating $q(x)^2\ge A^2(1-|x|/h)^2$ over $I$,
we then obtain that
\[
 \int_Iq(x)^2\,dx
 \ge A^2\int_I(1-|x|/h)^2\,dx
 =\frac{2hA^2}{3}=\frac{A^2L}{3}.
\]
This proves \eqref{qmass}, which completes the proof of
Lemma~\ref{profile}.
\end{proof}

Let $N\ge2$ be fixed. For any $R>0$, set $d=R+L/2$
and $\Omega=\Omega_{R,d}$.
Define for any $t>d+R$, the bounded domain
\begin{equation}
  \label{D_t}
 D_t:=\Omega\cap B_t(0).
\end{equation}
Write $(x,y)\in\R\times\R^{N-1}$.
We first extend the positive solution $q(x)$ of \eqref{q}
obtained in Lemma~\ref{profile} by zero to $\R$ and define
\begin{equation}\label{Q}
 Q(x,y):=q(x),
 \ \ (x,y)\in\overline{\Omega}.
\end{equation}
We prove that $Q$ is a weak subsolution of \eqref{problem}.
Since $d-R=L/2=h$, we have $x\ge h$ for any
$(x,y)\in\overline{B_R(de_1)}$ and $x\le-h$ for any
$(x,y)\in\overline{B_R(-de_1)}$.
Using the fact that $q\in C^2([-h,h])$ and $q(-h)=q(h)=0$,
we then deduce from \eqref{Q} that $Q$ is locally
Lipschitz in $\Omega$ and $Q=0$ on $\partial\Omega$.
For any nonnegative $\varphi\in C_c^\infty(\Omega)$,
we deduce from \eqref{q} and \eqref{Q} that
\begin{equation}\label{Qsub}
 \begin{aligned}
  \int_\Omega\nabla Q\cdot\nabla\varphi\,dx\,dy
  &=\int_{\R^{N-1}}\int_{-h}^h
    q'(x)\varphi_x(x,y)\,dx\,dy\\
  &=\int_{\R^{N-1}}\int_{-h}^h
    f(q(x))\varphi(x,y)\,dx\,dy\\
  &\ \ +\int_{\R^{N-1}}
    \bigl[q'(h-)\varphi(h,y)
    -q'(-h+)\varphi(-h,y)\bigr]\,dy\\
  &\le\int_\Omega f(Q)\varphi\,dx\,dy,
 \end{aligned}
\end{equation}
where the last inequality holds since
$q'(-h+)>0>q'(h-)$ and $\varphi\ge0$.
Since $Q=0$ on $\partial\Omega$,
we conclude from \eqref{Qsub} that $Q$ is a weak subsolution
of \eqref{problem}.

We next establish the following local regularity estimate
of weak solutions for \eqref{problem}.
Here $\Tr$ denotes the boundary trace.

\begin{lemma}\label{regularity}
Suppose that $f$ satisfies \eqref{monostable},
$\Omega=\Omega_{R,d}$ with $d>R>0$,
$D_t$ is as in \eqref{D_t}, $T>d+R$
and $u\in H^1(D_{T+2})$ is a weak solution of
\begin{equation}\label{weak}
 \begin{gathered}
 -\Delta u=f(u)\,\ \ \text{in}\ \ D_{T+2},\ \
 0\le u\le1\,\ \ \text{a.e. in}\ \ D_{T+2},\ \
 \Tr u=0\,\ \ \text{on}\ \ \partial\Omega.
 \end{gathered}
\end{equation}
Then
\begin{equation}\label{C2bound}
 \norm{u}_{C^{2,1/2}(\overline{D_T})}\le C,
\end{equation}
where $C>0$ depends only on $N,T,f,R,d$.
\end{lemma}

\begin{proof}
Throughout the proof, $C>0$ is a constant depending only on
$N,T,f,R,d$ and its value may change between estimates.
Since $\partial\Omega$ is smooth and
$\operatorname{dist}(\overline{D_{T+1}},
\partial B_{T+2}(0))=1$,
we deduce from \eqref{weak} and
\cite[Corollary~8.36]{GT2001} that
\begin{equation}\label{C1bound}
 \begin{aligned}
  \norm{u}_{C^{1,1/2}(\overline{D_{T+1}})}
  &\le C\bigl(
  \norm{u}_{L^\infty(D_{T+2})}
  +\norm{f(u)}_{L^\infty(D_{T+2})}
  \bigr)
  \le C.
 \end{aligned}
\end{equation}
Choose $\eta\in C_c^\infty(B_{T+1}(0))$ such that
$0\le\eta\le1$ and $\eta=1$ on $B_T(0)$.
Since $\Tr u=0$ on $\partial\Omega$ and
$\eta=0$ on $\partial B_{T+2}(0)$,
we have $\Tr(\eta u)=0$ on $\partial D_{T+2}$,
and hence $\eta u\in H_0^1(D_{T+2})$.
We deduce from \eqref{weak} that
\begin{equation}\label{cutoff}
 (-\Delta+1)(\eta u)
 =\eta(f(u)+u)-2\nabla\eta\cdot\nabla u-u\Delta\eta
 \,\ \ \text{in}\ \ D_{T+2}
\end{equation}
in the weak sense.
Using the Lipschitz continuity of $f$ on $[0,1]$
and the compact support of $\eta$ in $B_{T+1}(0)$,
we then deduce from \eqref{C1bound} that
\begin{equation}\label{rhsbound}
 \norm{
 \eta(f(u)+u)-2\nabla\eta\cdot\nabla u-u\Delta\eta
 }_{C^{0,1/2}(\overline{D_{T+2}})}
 \le C.
\end{equation}
It therefore follows from \cite[Theorem~6.14]{GT2001}
that there exists $w\in C^{2,1/2}(\overline{D_{T+2}})$
such that
\[
 \begin{cases}
  (-\Delta+1)w
  =\eta(f(u)+u)-2\nabla\eta\cdot\nabla u-u\Delta\eta
  \,\ \ \text{in}\ \ D_{T+2},\\
  w=0\,\ \ \text{on}\ \ \partial D_{T+2}.
 \end{cases}
\]
Testing $(-\Delta+1)(w-\eta u)=0$ in $D_{T+2}$
with $w-\eta u\in H_0^1(D_{T+2})$,
we then obtain that
\[
 \int_{D_{T+2}}
 \bigl[|\nabla(w-\eta u)|^2+|w-\eta u|^2\bigr]\,dx\,dy=0.
\]
Thus $w=\eta u$.
Applying the global Schauder estimate
\cite[Theorem~6.6]{GT2001} and using the fact that
$0\le\eta u\le1$ in $D_{T+2}$,
we then derive from \eqref{cutoff} and \eqref{rhsbound} that
\[
 \norm{\eta u}_{C^{2,1/2}(\overline{D_{T+2}})}
 \le C.
\]
Since $\eta=1$ on $B_T(0)$,
this proves \eqref{C2bound}.

By the compact embedding
$C^{2,1/2}(\overline{D_T})\hookrightarrow C^2(\overline{D_T})$,
we further deduce from \eqref{C2bound}
that the functions $u|_{D_T}$ obtained from weak solutions $u$
of \eqref{weak} form a relatively compact subset
of $C^2(\overline{D_T})$.
Since $u\in C^{2,1/2}(\overline{D_T})$ and
$\Tr u=0$ on $\partial\Omega$,
we also have $u=0$ on $\partial\Omega$.
This completes the proof of Lemma~\ref{regularity}.
\end{proof}

Employing the subsolution $Q$ of \eqref{problem} in \eqref{Qsub},
we construct a positive bounded solution $U$
of \eqref{problem} satisfying $U\ge Q$ in $\Omega$.

\begin{proposition}\label{upper}
Suppose that $f$ satisfies \eqref{monostable} and \eqref{criterion},
$L,Q$ are defined by \eqref{L} and \eqref{Q} respectively,
and $\Omega=\Omega_{R,d}$ with $R>0$ and $d=R+L/2$.
Then there exists a positive bounded solution
$U\in C^2(\Omega)\cap C(\overline\Omega)$ of
\eqref{problem} such that
\begin{equation}\label{Ubounds}
 0<U<1,\ \ 0\le Q\le U
 \,\ \ \text{in}\ \ \Omega.
\end{equation}
\end{proposition}
\begin{proof}
Since $-\Delta1=0=f(1)$ in $\Omega$ and
$1\ge0$ on $\partial\Omega$, the constant function $1$
is a supersolution of \eqref{problem}.
Fix $S>d+R+1$. Using the weak subsolution $Q$
and the supersolution $1$ of \eqref{problem},
we apply the monotone iteration method on $D_S$.
Choose $\ell_S\in C^\infty(\overline{D_S})$ such that
$\ell_S=0$ on $\partial\Omega$ and
$\ell_S=1$ on $\partial B_S(0)$.
Define
\[
 \mu:=1+\max_{0\le s\le1}|f'(s)|,
 \ \ G(s):=f(s)+\mu s,\ \ s\in[0,1].
\]
We calculate that
\[
 G'(s)=f'(s)+\mu\ge1
 \ \ \text{for any}\ \ 0\le s\le1,
\]
which implies that $G$ is strictly increasing on $[0,1]$.
Set $w_0=Q|_{D_S}$ and define $w_{j+1}$
for each integer $j\ge0$ by
\begin{equation}\label{iteration}
 \begin{cases}
  (-\Delta+\mu)w_{j+1}=G(w_j)\,\ \ \text{in}\ \ D_S,\\
  w_{j+1}=0\,\ \ \text{on}\ \ \partial\Omega,\\
  w_{j+1}=1\,\ \ \text{on}\ \ \partial B_S(0).
 \end{cases}
\end{equation}
Define the continuous bilinear form
$a_S:H_0^1(D_S)\times H_0^1(D_S)\to\R$:
\[
 a_S(z,\phi)
 :=\int_{D_S}
 \bigl(\nabla z\cdot\nabla\phi+\mu z\phi\bigr)\,dx\,dy.
\]
Since $\mu\ge1$, we have
\[
 a_S(z,z)\ge\norm{z}_{H^1(D_S)}^2,
 \ \ \forall\, z\in H_0^1(D_S).
\]
Suppose $0\le w_j\le1$ almost everywhere in $D_S$
for some integer $j\ge0$.
Since $G$ is bounded on $[0,1]$ and
$\ell_S\in C^\infty(\overline{D_S})$,
we obtain that
\[
 G(w_j)+\Delta\ell_S-\mu\ell_S\in L^2(D_S).
\]
It then follows from the Lax--Milgram theorem
\cite[Theorem~4.20]{Hunter2014} that there exists a unique
$v\in H_0^1(D_S)$ satisfying
\[
 (-\Delta+\mu)v
 =G(w_j)+\Delta\ell_S-\mu\ell_S
 \,\ \ \text{in}\ \ D_S
\]
in the weak sense.
Therefore, $w_{j+1}:=\ell_S+v$ is the unique weak solution
of \eqref{iteration}.

For any nonnegative $\varphi\in H_0^1(D_S)$,
choose nonnegative $\varphi_n\in C_c^\infty(D_S)$ such that
$\varphi_n\to\varphi$ in $H^1(D_S)$ as $n\to+\infty$.
Since $Q\in H^1(D_S)$ and $f(Q)\in L^2(D_S)$,
we deduce from \eqref{Qsub} that
\begin{equation}\label{Qweak}
 \begin{aligned}
  \int_{D_S}\nabla Q\cdot\nabla\varphi\,dx\,dy
  &=\lim_{n\to+\infty}
    \int_{D_S}\nabla Q\cdot\nabla\varphi_n\,dx\,dy\\
  &\le\lim_{n\to+\infty}
    \int_{D_S}f(Q)\varphi_n\,dx\,dy\\
  &=\int_{D_S}f(Q)\varphi\,dx\,dy.
 \end{aligned}
\end{equation}
Since $w_0=Q|_{D_S}$ and $G(Q)=f(Q)+\mu Q$,
we deduce from \eqref{iteration} that for any nonnegative $\varphi\in H_0^1(D_S)$, 
\[
 \int_{D_S}
 \bigl(\nabla w_1\cdot\nabla\varphi+\mu w_1\varphi\bigr)\,dx\,dy
 =
 \int_{D_S}\bigl(f(Q)+\mu Q\bigr)\varphi\,dx\,dy. 
\]
We then obtain from \eqref{Qweak} that
\begin{equation}\label{w1lower}
 \begin{aligned}
 &\int_{D_S}
 \bigl[\nabla(w_1-Q)\cdot\nabla\varphi
 +\mu(w_1-Q)\varphi\bigr]\,dx\,dy\\
 &=\int_{D_S}f(Q)\varphi\,dx\,dy
 -\int_{D_S}\nabla Q\cdot\nabla\varphi\,dx\,dy
 \ge0.
 \end{aligned}
\end{equation}
Since $Q=0$ on $\partial\Omega$ and
$0\le Q\le A<1$ on $\overline{D_S}$,
we deduce from \eqref{iteration} that
$\Tr(w_1-Q)=0$ on $\partial\Omega$ and
$\Tr(w_1-Q)=1-Q\ge0$ on $\partial B_S(0)$,
which implies that
\[
 (w_1-Q)_-:=\max\{Q-w_1,0\}\in H_0^1(D_S).
\]
Testing \eqref{w1lower} with $(w_1-Q)_-$,
we then obtain that
\[
 -\int_{D_S}
 \bigl[|\nabla(w_1-Q)_-|^2+\mu(w_1-Q)_-^2\bigr]\,dx\,dy
 \ge0.
\]
Thus $w_1\ge Q$ almost everywhere in $D_S$.
Since $G$ is increasing on $[0,1]$ and $G(1)=\mu$,
we obtain from \eqref{iteration} that
\begin{equation}\label{w1upper}
 (-\Delta+\mu)(1-w_1)
 =G(1)-G(Q)\ge0
 \,\ \ \text{in}\ \ D_S
\end{equation}
in the weak sense.
It follows from \eqref{iteration} that
$\Tr(1-w_1)=1$ on $\partial\Omega$ and
$\Tr(1-w_1)=0$ on $\partial B_S(0)$,
which implies that $(1-w_1)_-\in H_0^1(D_S)$.
Testing \eqref{w1upper} with $(1-w_1)_-$,
we then obtain that $Q\le w_1\le1$ almost everywhere in $D_S$.

Suppose that $Q\le w_{j-1}\le w_j\le1$
almost everywhere in $D_S$ for some integer $j\ge1$.
Since $G$ is increasing on $[0,1]$ and $G(1)=\mu$,
we deduce from \eqref{iteration} that
in the weak sense, 
\begin{equation}\label{itercompare}
 \begin{aligned}
 (-\Delta+\mu)(w_{j+1}-w_j)
 &=G(w_j)-G(w_{j-1})\ge0
 \,\ \ \text{in}\ \ D_S,\\
 (-\Delta+\mu)(1-w_{j+1})
 &=G(1)-G(w_j)\ge0
 \,\ \ \text{in}\ \ D_S. 
 \end{aligned}
\end{equation}
It follows from \eqref{iteration} that
$\Tr(w_{j+1}-w_j)=0$ and
$\Tr(1-w_{j+1})\ge0$ on $\partial D_S$,
which implies that
$(w_{j+1}-w_j)_-,(1-w_{j+1})_-\in H_0^1(D_S)$.
Testing the two inequalities in \eqref{itercompare}
with $(w_{j+1}-w_j)_-$ and $(1-w_{j+1})_-$, respectively,
we then obtain that $w_j\le w_{j+1}\le1$
almost everywhere in $D_S$.
Using induction, we then obtain that
\begin{equation}\label{monotone}
 Q\le w_j\le w_{j+1}\le1
 \,\ \ \text{a.e. in}\ \ D_S
 \ \ \text{for each integer}\ \ j\ge0.
\end{equation}
Since $G$ is bounded on $[0,1]$, we have
\[
 \norm{G(w_j)}_{L^2(D_S)}
 \le |D_S|^{1/2}\max_{0\le s\le1}|G(s)|
 \ \ \text{for each integer}\ \ j\ge0.
\]
Testing \eqref{iteration} with $w_{j+1}-\ell_S$
and using the coercivity of $a_S$,
we then deduce from \eqref{monotone} that
for each integer $j\ge0$, 
\[
 \begin{aligned}
 \norm{w_{j+1}-\ell_S}_{H^1(D_S)}^2
 &\le a_S(w_{j+1}-\ell_S,w_{j+1}-\ell_S)\\
 &=\int_{D_S}
 \bigl[G(w_j)+\Delta\ell_S-\mu\ell_S\bigr]
 (w_{j+1}-\ell_S)\,dx\,dy\\
 &\le C_S\norm{w_{j+1}-\ell_S}_{H^1(D_S)},
 \end{aligned}
\]
where
\[
 C_S:=|D_S|^{1/2}\max_{0\le s\le1}|G(s)|
 +\norm{\Delta\ell_S-\mu\ell_S}_{L^2(D_S)}.
\]
Since $D_S,G,\mu$ and $\ell_S$ are independent of $j$,
the constant $C_S$ is independent of $j$.
We therefore obtain that
\begin{equation}\label{H1bound}
 \norm{w_{j+1}-\ell_S}_{H^1(D_S)}\le C_S
 \ \ \text{for each integer}\ \ j\ge0.
\end{equation}
It follows from \eqref{monotone} that there exists
$u_S\in L^\infty(D_S)$ such that
\[
 w_j\to u_S
 \,\ \ \text{a.e. in}\ \ D_S
 \ \ \text{as}\ \ j\to+\infty.
\]
Applying the dominated convergence theorem
and using the Lipschitz continuity of $G$ on $[0,1]$,
we then obtain that
\begin{equation}\label{L2conv}
 w_j\to u_S,
 \ \ G(w_j)\to G(u_S)
 \,\ \ \text{strongly in}\ \ L^2(D_S)
 \ \ \text{as}\ \ j\to+\infty.
\end{equation}
Since $\ell_S$ is fixed, we deduce from \eqref{H1bound}
that $\{w_{j+1}\}$ is bounded in $H^1(D_S)$.
By the reflexivity of $H^1(D_S)$,
we further deduce from \eqref{L2conv}
that there exists a subsequence $\{j_\ell\}$ such that
$j_\ell\to+\infty$ and
\[
  w_{j_\ell+1}\rightharpoonup u_S
  \,\ \ \text{in}\ \ H^1(D_S),\ \
  w_{j_\ell}\to u_S
  \,\ \ \text{in}\ \ L^2(D_S)
  \ \ \text{as}\ \ \ell\to+\infty.
\]
Since $G$ is Lipschitz on $[0,1]$,
we have $G(w_{j_\ell})\to G(u_S)$
in $L^2(D_S)$ as $\ell\to+\infty$.
Applying the weak continuity of
$\Tr:H^1(D_S)\to L^2(\partial D_S)$,
we then pass to the limit in \eqref{iteration}
and \eqref{monotone} with $j=j_\ell$
and obtain that
\begin{equation}\label{uS}
 \begin{gathered}
 -\Delta u_S=f(u_S)\,\ \ \text{in}\ \ D_S,
 \ \ 0\mathrel{\le}Q\le u_S\le1
 \,\ \ \text{a.e. in}\ \ D_S,\\
 \Tr u_S=0\,\ \ \text{on}\ \ \partial\Omega,
 \ \ \Tr u_S=1\,\ \ \text{on}\ \ \partial B_S(0).
 \end{gathered}
\end{equation}

Choose a sequence $\{S_m\}$ such that $S_m>d+R+1$
for each integer $m\ge1$ and
$S_m\to+\infty$ as $m\to+\infty$.
For any fixed $T>d+R$, we have $S_m>T+2$
for any sufficiently large $m$.
It then follows from \eqref{uS} that
for any sufficiently large $m$, 
$u_{S_m}|_{D_{T+2}}$ satisfies \eqref{weak}. 
Using the compact embedding
$C^{2,1/2}(\overline{D_T})\hookrightarrow C^2(\overline{D_T})$
and a diagonal argument,
we then deduce from Lemma~\ref{regularity} that
there exist a function $U\in C^2_{\mathrm{loc}}(\overline\Omega)$
and a subsequence, still denoted by $\{u_{S_m}\}$,
such that, for any fixed $T>d+R$,
\begin{equation}\label{Ulimit}
 u_{S_m}|_{\overline{D_T}}\to U|_{\overline{D_T}}
 \,\ \ \text{in}\ \ C^2(\overline{D_T})
 \ \ \text{as}\ \ m\to+\infty.
\end{equation}
It therefore follows from \eqref{uS} and \eqref{Ulimit} that
$U\in C^2(\Omega)\cap C(\overline\Omega)$
is a bounded solution of \eqref{problem} and
$Q\le U\le1$ in $\Omega$.

Since $N\ge2$, the domain $\Omega$ is connected.
Applying the strong minimum principle
\cite[Theorem~3.5]{GT2001} to
$\Delta U=-f(U)\le0$ in $\Omega$ and using the fact that
$U\ge Q\not\equiv0$,
we then obtain that $U>0$ in $\Omega$.
To prove that $0<U<1$ in $\Omega$, define
$w(x,y):=1-U(x,y)$ and
\begin{equation}\label{coefficient}
 \sigma(s):=
 \begin{cases}
  \dfrac{f(s)}{1-s},&0\le s<1,\\
  -f'(1),&s=1.
 \end{cases}
\end{equation}
It follows from \eqref{monostable} that
$\sigma\in C([0,1])$ and $\sigma\ge0$ on $[0,1]$.
We thus deduce from \eqref{problem} and \eqref{coefficient} that
\begin{equation}\label{strict}
 \Delta w-\sigma(U)w=0
 \,\ \ \text{in}\ \ \Omega.
\end{equation}
Since $\sigma(U)$ is bounded and nonnegative in $\Omega$
and $w=1$ on $\partial\Omega$,
the strong minimum principle
then yields that $w>0$ in $\Omega$.
Thus $0<U<1$ in $\Omega$.
This proves \eqref{Ubounds}, which completes the proof of
Proposition~\ref{upper}.
\end{proof}

\section{Construction by energy minimization}\label{solutions}
The purpose of this section is to construct a positive bounded solution
 of \eqref{problem} by energy minimization.
For any $d>R>0$, set $\Omega=\Omega_{R,d}$.
Define 
\begin{equation}\label{defineW}
 W(s):=F(1)-F(s), \ \ s\in[0,1]. 
\end{equation}
We obtain from \eqref{monostable} and \eqref{defineW} that
\begin{equation}\label{W}
 \begin{gathered}
  W(s)>0,\ \ s \in [0,1);\ \
  \lim_{s\nearrow1}\frac{W(s)}{(1-s)^2}
  =-\frac{f'(1)}2>0.
 \end{gathered}
\end{equation}
Thus $s\mapsto W(s)/(1-s)^2$ can extend to a positive
continuous function on $[0,1]$.
We therefore deduce from \eqref{W} that there exist constants
$c_1,c_2>0$ depending only on $f$ such that
\begin{equation}\label{Wbounds}
 c_1(1-s)^2\le W(s)\le c_2(1-s)^2
 \ \ \text{for any}\ \ s\in[0,1].
\end{equation}

Define the affine space $\mathcal X$
and its constrained subset $\mathcal A$ by
\begin{equation}\label{admissible}
 \begin{aligned}
  \mathcal X
  &=\bigl\{v:v-1\in H^1(\Omega),\ \ \Tr v=0
      \,\ \ \text{on}\ \ \partial\Omega\bigr\},\\
  \mathcal A
  &=\bigl\{v\in\mathcal X:0\le v\le1
      \,\ \ \text{a.e. in}\ \ \Omega\bigr\}.
 \end{aligned}
\end{equation}
Here $\Tr v$ denotes the trace of
$v|_{D_T}$ on $\partial\Omega$
and does not depend on the choice of $T>d+R$.
Define the energy functional $J$ on $\mathcal A$ by
\begin{equation}\label{J}
 J(v):=\int_\Omega
 \bigl[\frac12|\nabla v|^2+W(v)\bigr]\,dx\,dy,
\end{equation}
where $W(s)=F(1)-F(s)$ is defined by \eqref{defineW}.
It then follows from \eqref{Wbounds}, \eqref{admissible}
and \eqref{J} that
\begin{equation}\label{coercivity}
 0<c_0\norm{v-1}_{H^1(\Omega)}^2
 \le J(v)
 \le C_0\norm{v-1}_{H^1(\Omega)}^2
 <+\infty,
 \ \ \forall\, v\in\mathcal A,
\end{equation}
where $c_0:=\min\{1/2,c_1\}>0$ and
$C_0:=\max\{1/2,c_2\}$ depend only on $f$.

\begin{lemma}\label{minimizer}
Suppose that $f$ satisfies \eqref{monostable},
$\Omega=\Omega_{R,d}$ with $d>R>0$,
and $\mathcal A,J$ are defined by \eqref{admissible}
and \eqref{J}, respectively.
Then there exists $V\in\mathcal A$ such that
\begin{equation}\label{minimum}
 J(V)=\inf_{v\in\mathcal A}J(v)<+\infty.
\end{equation}
Moreover, $V\in C^2(\Omega)\cap C(\overline\Omega)$ is a positive
bounded solution of \eqref{problem} satisfying
$0<V<1$ in $\Omega$.
\end{lemma}

\begin{proof}
We first show that $\mathcal A\ne\varnothing$.
Choose $T>d+R$ and $v_0\in C^\infty(\Omega)$ such that
$0\le v_0\le1$ in $\Omega$ and
\[
 v_0=0\,\ \ \text{in}\ \ D_T,
 \ \ v_0=1\,\ \ \text{in}\ \ \Omega\setminus D_{T+1}.
\]
Since $v_0-1\in H^1(\Omega)$ and
$\Tr v_0=0$ on $\partial\Omega$,
we deduce from \eqref{admissible} that $v_0\in\mathcal A$.
Thus, $\mathcal A\ne\varnothing$. 
We then obtain from \eqref{coercivity} that there exists
a sequence $\{v_j\}\subset\mathcal A$ such that
\[
 J(v_j)\to\inf_{v\in\mathcal A}J(v)
 \ \ \text{as}\ \ j\to+\infty.
\]
It follows from \eqref{coercivity} that
$\{v_j-1\}$ is bounded in $H^1(\Omega)$.
Up to a subsequence, we may assume that
\[
 v_j-1\rightharpoonup V-1
 \,\ \ \text{in}\ \ H^1(\Omega)
 \ \ \text{as}\ \ j\to+\infty,
\]
where $V-1\in H^1(\Omega)$.
Using the compact embedding
$H^1(D_t)\hookrightarrow L^2(D_t)$
for any fixed $t>d+R$ and a diagonal argument,
we may also assume that
\[
 v_j\to V
 \,\ \ \text{a.e. in}\ \ \Omega
 \ \ \text{as}\ \ j\to+\infty.
\]
Since $0\le v_j\le1$ almost everywhere in $\Omega$
for each integer $j\ge1$,
we have $0\le V\le1$ almost everywhere in $\Omega$.
Using the weak continuity of
$\Tr:H^1(D_T)\to L^2(\partial\Omega)$,
we then deduce from \eqref{admissible} that
$\Tr(V-1)=-1$ and hence $\Tr V=0$
on $\partial\Omega$.
We thus get that $V\in\mathcal A$.
Applying the weak lower semicontinuity of the
$L^2(\Omega)$ norm to $\{\nabla v_j\}$
and Fatou's lemma to the nonnegative functions $W(v_j)$,
we then obtain that
\[
 \inf_{v\in\mathcal A}J(v)
 \le J(V)
 \le\liminf_{j\to+\infty}J(v_j)
 =\inf_{v\in\mathcal A}J(v).
\]
This proves \eqref{minimum}.

To prove that $V$ satisfies \eqref{problem},
we define the extension $\widetilde W(s)$ of $W(s)$ to $\R$ by
\begin{equation}\label{Wtilde}
 \widetilde W(s):=
 \begin{cases}
 F(1),&s<0,\\
 W(s),&0\le s\le1,\\
 0,&s>1.
 \end{cases}
\end{equation}
Since $f$ is Lipschitz on $[0,1]$ and $f(0)=f(1)=0$,
we get that $\widetilde W\in C^{1,1}(\R)$
and $\widetilde W'\in L^\infty(\R)$.
Using the fact that $0<F(1)\le c_2$ and $(s-1)^2\ge1$ for any $s<0$,
we then deduce from \eqref{Wbounds} and \eqref{Wtilde} that
\begin{equation}\label{Wtildebound}
 0\le\widetilde W(s)\le c_2(s-1)^2,
 \ \ \forall\, s\in\R.
\end{equation}
We also define the extension $\widetilde J$ of $J$
from $\mathcal A$ to $\mathcal X$ by
\[
 \widetilde J(z):=\int_\Omega
 \bigl[\frac12|\nabla z|^2+\widetilde W(z)\bigr]\,dx\,dy.
\]
It follows from \eqref{admissible} and \eqref{Wtildebound}
that $0\le\widetilde J(z)<+\infty$ for any $z\in\mathcal X$.

Define the truncation function
\[
 P(s):=\min\bigl\{1,\max\{0,s\}\bigr\}, \ \ s\in\R.
\]
For any $z\in\mathcal X$, denote by $Pz$
the composition $P\circ z$.
Applying the Sobolev chain rule to $z-1\in H^1(\Omega)$
with the $1$-Lipschitz function $s\mapsto P(1+s)-1$,
we then obtain that $Pz-1\in H^1(\Omega)$ and
\begin{equation}\label{Pbounds}
 |Pz-1|\le|z-1|,
 \ \ |\nabla(Pz)|\le|\nabla z|
 \,\ \ \text{a.e. in}\ \ \Omega.
\end{equation}
Since $P$ is Lipschitz continuous,
we deduce from \eqref{admissible} that
\[
 \Tr(Pz)=P(\Tr z)=P(0)=0
 \,\ \ \text{on}\ \ \partial\Omega.
\]
This implies that $Pz\in\mathcal A$.
Since $\widetilde W(Pz)=\widetilde W(z)$
almost everywhere in $\Omega$,
we deduce from \eqref{minimum} and \eqref{Pbounds} that
\begin{equation}\label{fullmin}
 \widetilde J(V)=J(V)\le J(Pz)
 =\widetilde J(Pz)\le\widetilde J(z), 
 \ \ \forall\, z\in\mathcal X.
\end{equation}
This proves that $V$ minimizes $\widetilde J$ on $\mathcal X$.

For any $\phi\in C_c^\infty(\Omega)$ and $t\in\R$,
it follows from \eqref{admissible} that
$V+t\phi\in\mathcal X$.
Since $\widetilde W'\in L^\infty(\R)$ and
$\phi\in C_c^\infty(\Omega)$, we have
\begin{equation}\label{Wquotient}
 \Bigl|
 \frac{\widetilde W(V+t\phi)-\widetilde W(V)}{t}
 \Bigr|
 \le\norm{\widetilde W'}_{L^\infty(\R)}|\phi|
 \in L^1(\Omega)
 \ \ \text{for any}\ \ t\ne0.
\end{equation}
Using the fact that $\widetilde W\in C^1(\R)$, we then obtain that
\begin{equation}\label{Wlimit}
 \frac{\widetilde W(V+t\phi)-\widetilde W(V)}{t}
 \to\widetilde W'(V)\phi
 \,\ \ \text{a.e. in}\ \ \Omega
 \ \ \text{as}\ \ t\to0.
\end{equation}
Applying the dominated convergence theorem,
we then obtain from \eqref{Wquotient} and \eqref{Wlimit} that
\begin{equation}\label{Wdiff}
 \frac{d}{dt}
 \int_\Omega\widetilde W(V+t\phi)\,dx\,dy
 \biggr|_{t=0}
 =\int_\Omega\widetilde W'(V)\phi\,dx\,dy.
\end{equation}
Differentiating $\widetilde J(V+t\phi)$ at $t=0$,
we thus deduce from \eqref{Wtilde}, \eqref{fullmin}
and \eqref{Wdiff} that
\begin{equation}\label{Vweak}
 \int_\Omega\nabla V\cdot\nabla\phi\,dx\,dy
 =\int_\Omega f(V)\phi\,dx\,dy, 
 \ \ \forall \, \phi\in C_c^\infty(\Omega).
\end{equation}

Since $V-1\in H^1(\Omega)$,
we have $V|_{D_{T+2}}\in H^1(D_{T+2})$
for any $T>d+R$.
Applying Lemma~\ref{regularity},
we then obtain from \eqref{admissible} and \eqref{Vweak} that
$V\in C^{2,1/2}(\overline{D_T})$ for any $T>d+R$
and $V=0$ on $\partial\Omega$.
If $V\equiv0$, then $V-1=-1\notin L^2(\Omega)$,
which however contradicts \eqref{admissible}.
Thus $V\not\equiv0$.
Applying the strong minimum principle to
$\Delta V=-f(V)\le0$ in the connected domain $\Omega$,
we then conclude that $V>0$ in $\Omega$.
Define $w(x,y):=1-V(x,y)\ge0$ in $\Omega$.
It follows from \eqref{coefficient} and \eqref{Vweak} that
\[
 \Delta w-\sigma(V)w=0
 \,\ \ \text{in}\ \ \Omega.
\]
Since $\sigma(V)$ is bounded and nonnegative in $\Omega$
and $w=1$ on $\partial\Omega$,
we deduce from the strong minimum principle that
$w>0$ and hence $0\mathrel{<}V<1$ in $\Omega$.
This completes the proof of Lemma~\ref{minimizer}.
\end{proof}

\section{Proof of Theorem~\ref{main}}\label{proof}
The purpose of this section is to complete the proof of
Theorem~\ref{main} by proving that the positive bounded 
solutions $U,V$
of \eqref{problem} constructed in
Sections~\ref{prelim} and~\ref{solutions}
are distinct for any $R\ge R_0$.
Since $U\ge Q \ge 0$ in $\Omega$, where $Q$ is defined by \eqref{Q},
it suffices to prove that 
$V(x,y)<Q(x,y)$ for some $(x,y)\in\Omega$.
We also prove Corollaries~\ref{scale} and
\ref{multiballs} at the end of this section.

Set $k=N-1$ and define
\begin{equation}\label{constants}
 \begin{gathered}
 b:=\frac12\Bigl(L+\frac\pi{\sqrt M}\Bigr),
 \ \ \kappa:=\frac12\Bigl(\frac{\pi^2}{b^2}-M\Bigr),
 \ \ c:=\frac{\kappa A^2L}{3},\\
 K:=b\Bigl(\frac{\pi^2}{8}+F(1)\Bigr),
 \ \ H:=2k\Bigl(1+\frac{2K}{c}\Bigr).
 \end{gathered}
\end{equation}
We also define
\begin{equation}\label{radius}
 R_0:=H+2+\frac{2(H+1)^2}{b-L}.
\end{equation}
The constants $b,\kappa,c,K$ depend only on $f$,
while $H,R_0$ depend only on $f,N$.
Throughout this section, let $R\ge R_0$ be arbitrary
and set $d=R+L/2$ and $\Omega=\Omega_{R,d}$.
It follows from \eqref{Lbound}, \eqref{constants}
and \eqref{radius} that
\begin{equation}\label{positive}
 \begin{gathered}
 L<b<\frac\pi{\sqrt M},
 \ \ \kappa>0,
 \ \ c>0,
 \ \ K>0,\\
 H>2k,
 \ \ R>H+1,
 \ \ d>R.
 \end{gathered}
\end{equation}
We first estimate
$\int_\alpha^\beta[\frac12|z'|^2-F(z)]\,dx$ from below
for any $z\in H_0^1\bigl((\alpha,\beta)\bigr)$
satisfying $0\le z\le1$ almost everywhere in $(\alpha,\beta)$,
where $\beta-\alpha\le b$.

\begin{lemma}\label{interval}
Suppose that $f$ satisfies \eqref{monostable} and \eqref{criterion},
$b,\kappa$ are defined by \eqref{constants}
and $0<\beta-\alpha\le b$.
Then for any $z\in H_0^1\bigl((\alpha,\beta)\bigr)$ satisfying
$0\le z\le1$ almost everywhere in $(\alpha,\beta)$,
\begin{equation}\label{Ienergy}
 \int_\alpha^\beta
 \bigl[\frac12|z'|^2-F(z)\bigr]\,dx
 \ge\kappa\int_\alpha^\beta z^2\,dx. 
\end{equation}
\end{lemma}
\begin{proof}
Set $\ell=\beta-\alpha$ and define
\begin{equation}\label{phi}
 \phi(x):=\sin\Bigl(\frac{\pi(x-\alpha)}{\ell}\Bigr)
 \,\ \ \text{on}\ \ (\alpha,\beta).
\end{equation}
We deduce from \eqref{phi} that for any $z\in C_c^\infty\bigl((\alpha,\beta)\bigr)$,
\begin{equation}\label{phiidentity}
 \begin{aligned}
  \int_\alpha^\beta
  \phi^2\Bigl|\Bigl(\frac z\phi\Bigr)'\Bigr|^2\,dx
  &=\int_\alpha^\beta
  \Bigl[|z'|^2-\frac{\phi'}{\phi}(z^2)'
  +\Bigl(\frac{\phi'}{\phi}\Bigr)^2z^2\Bigr]\,dx\\
  &=\int_\alpha^\beta
  \Bigl[|z'|^2-\frac{\pi^2}{\ell^2}z^2\Bigr]\,dx
  \ge0.
 \end{aligned}
\end{equation}
By the density of $C_c^\infty\bigl((\alpha,\beta)\bigr)$
in $H_0^1\bigl((\alpha,\beta)\bigr)$,
we then conclude from \eqref{phiidentity} that
\begin{equation}\label{Poincare}
 \int_\alpha^\beta|z'|^2\,dx
 \ge\frac{\pi^2}{\ell^2}\int_\alpha^\beta z^2\,dx, 
 \ \ \forall\, z\in H_0^1\bigl((\alpha,\beta)\bigr).
\end{equation}
Since $\ell\le b$,
we further derive from \eqref{Fbound},
\eqref{constants} and \eqref{Poincare} that
for any $z\in H_0^1\bigl((\alpha,\beta)\bigr)$
satisfying $0\le z\le1$ almost everywhere in $(\alpha,\beta)$,
\[
 \int_\alpha^\beta
 \bigl[\tfrac12|z'|^2-F(z)\bigr]\,dx
 \ge\frac12\Bigl(\frac{\pi^2}{\ell^2}-M\Bigr)
       \int_\alpha^\beta z^2\,dx
 \ge\kappa\int_\alpha^\beta z^2\,dx.
\]
This proves \eqref{Ienergy}, which completes the proof of
Lemma~\ref{interval}.
\end{proof}

Define for any $y\in\R^k$ satisfying $|y|\le H+1$,
\begin{equation}\label{g}
 g(y):=d-\sqrt{R^2-|y|^2},
\end{equation}
and set
\begin{equation}\label{channel}
 \begin{gathered}
 \mathcal C=\bigl\{(x,y)\in\R\times\R^k:|y|<H+1,\ \ |x|<g(y)\bigr\},\\
 \mathcal C_0=\mathcal C\cap\{|y|<H\},\ \ 
 \mathcal C_1=\mathcal C\cap\{H<|y|<H+1\}.
 \end{gathered}
\end{equation}
For any $y\in\R^k$ satisfying $|y|\le H+1$,
we deduce from \eqref{g} that
\[
 (g(y),y)\in\partial B_R(de_1),
 \ \ (-g(y),y)\in\partial B_R(-de_1).
\]
It then follows from \eqref{g} and \eqref{channel} that
\[
 \partial\mathcal C\cap\Omega
 =\bigl\{(x,y)\in\R\times\R^k:
 |y|=H+1,\ \ |x|<g(y)\bigr\}.
\]
Denote by $B_{H+1}^k(0)$ the open ball of radius $H+1$
centered at the origin in $\R^k$.
Since $R>H+1$, we deduce from \eqref{radius} and \eqref{g}
that $g$ is smooth on an open set containing
$\overline{B_{H+1}^k(0)}$ and satisfies
$g\ge L/2>0$ on $\overline{B_{H+1}^k(0)}$.
It then follows from \eqref{channel} that the map
$(t,y)\mapsto(tg(y),y)$ is a smooth bijection from
$[-1,1]\times\overline{B_{H+1}^k(0)}$
onto $\overline{\mathcal C}$,
with smooth inverse $(x,y)\mapsto(x/g(y),y)$.
Since $(-1,1)\times B_{H+1}^k(0)$ is a bounded Lipschitz domain,
we conclude that $\mathcal C$ is a bounded Lipschitz domain.

We also derive from \eqref{radius} and \eqref{g} that
for any $y\in\R^k$ satisfying $|y|\le H+1$, 
\begin{equation}\label{width}
 \begin{aligned}
  2g(y)
  &=L+\frac{2|y|^2}{R+\sqrt{R^2-|y|^2}}\\
  &\le L+\frac{2(H+1)^2}{R}
  \le L+\frac{2(H+1)^2}{R_0}<b. 
 \end{aligned}
\end{equation}

\begin{lemma}\label{separation}
Suppose that $f$ satisfies \eqref{monostable} and \eqref{criterion},
$L,Q,R_0$ are defined by \eqref{L}, \eqref{Q}
and \eqref{radius} respectively,
and $\Omega=\Omega_{R,d}$ with $R\ge R_0$ and $d=R+L/2$.
Then the energy minimizer $V$ in Lemma~\ref{minimizer}
satisfies $V(x,y)<Q(x,y)$ for some $(x,y)\in\Omega$.
\end{lemma}
\begin{proof}
On the contrary, suppose $V\ge Q$ in $\Omega$.
For any $y\in\R^k$ satisfying $|y|<H+1$,
we deduce from \eqref{g} that
$(\pm g(y),y)\in\partial\Omega$.
Since $V\in C^2(\overline{D_T})$ for any $T>d+R$
and $V=0$ on $\partial\Omega$, we obtain that
$V(\cdot,y)\in H_0^1\bigl((-g(y),g(y))\bigr)$.
It follows from \eqref{g} that
$g(y)\ge d-R=h$ for any $y\in\R^k$ satisfying $|y|<H+1$.
Since $V\ge Q$ in $\Omega$,
we deduce from \eqref{qmass}, \eqref{Q}, \eqref{constants},
\eqref{Ienergy} and \eqref{width} that for any $y\in\R^k$ satisfying $|y|<H+1$, 
\begin{equation}\label{slice}
 \begin{aligned}
 \int_{-g(y)}^{g(y)}
 \bigl[\tfrac12V_x^2-F(V)\bigr]\,dx
 &\ge\kappa\int_{-g(y)}^{g(y)}V^2\,dx\\
 &\ge\kappa\int_{-h}^{h}V^2\,dx
 \ge\kappa\int_{-h}^{h}q(x)^2\,dx\\
 &\ge\frac{\kappa A^2L}{3}=c. 
 \end{aligned}
\end{equation}
Since $|\nabla V|^2=V_x^2+|\nabla_yV|^2\ge V_x^2$,
integrating both sides of \eqref{slice} with respect to $y$
over $\{y\in\R^k:|y|<H\}$, we obtain from
\eqref{channel} that
\begin{equation}\label{center}
 \begin{aligned}
 &\int_{\mathcal C_0}
 \bigl[\tfrac12|\nabla V|^2-F(V)\bigr]\,dx\,dy \ge\int_{|y|<H}\int_{-g(y)}^{g(y)}
 \bigl[\tfrac12V_x^2-F(V)\bigr]\,dx\,dy
\ge c\omega_kH^k,
 \end{aligned}
\end{equation}
where $\omega_k$ denotes the volume of the unit ball in $\R^k$.

Define $\eta:\overline{B_{H+1}^k(0)}\to[0,1]$ by
\begin{equation}\label{eta}
 \eta(y):=
 \begin{cases}
 0,&|y|\le H,\\
 \sin\!\Bigl[\dfrac\pi2(|y|-H)\Bigr],&H<|y|\le H+1.
 \end{cases}
\end{equation}
Since $\eta$ is Lipschitz continuous and $V\in H^1(\mathcal C)$,
we obtain from \eqref{eta} that
$(\eta-1)V\in L^2(\mathcal C)$ and
\[
 \nabla\bigl((\eta-1)V\bigr)
 =(\eta-1)\nabla V+V(0,\nabla_y\eta)
 \in L^2(\mathcal C),
\]
where $|\eta-1|\le1$ and $|\nabla_y\eta|\le\pi/2$
almost everywhere in $\mathcal C$.
Thus $(\eta-1)V\in H^1(\mathcal C)$.
Using the fact that $V=0$ on $\partial\mathcal C\cap\partial\Omega$
and $\eta=1$ on $\partial\mathcal C\cap\Omega$,
we then obtain that
\[
 \Tr\bigl((\eta-1)V\bigr)=0
 \,\ \ \text{on}\ \ \partial\mathcal C,
\]
and hence $(\eta-1)V\in H_0^1(\mathcal C)$.
Extend $(\eta(y)-1)V(x,y)$ by zero to $\Omega$
and denote the extension by $\psi(x,y)$.
By the density of $C_c^\infty(\mathcal C)$
in $H_0^1(\mathcal C)$, we can choose
$\psi_j\in C_c^\infty(\mathcal C)$ such that
$\psi_j\to(\eta-1)V$ in $H^1(\mathcal C)$
as $j\to+\infty$.
Extending $\psi_j$ by zero to $\Omega$,
we then obtain a sequence in $C_c^\infty(\Omega)$,
still denoted by $\{\psi_j\}$, such that
\[
 \psi_j\to\psi
 \,\ \ \text{in}\ \ H^1(\Omega)
 \ \ \text{as}\ \ j\to+\infty,
\]
and hence $\psi\in H_0^1(\Omega)$.
Define
\[
 \widehat V(x,y):=V(x,y)+\psi(x,y)
 =
 \begin{cases}
 \eta(y)V(x,y)\,\ \ \text{in}\ \ \mathcal C,\\
 V(x,y)\,\ \ \text{in}\ \ \Omega\setminus\mathcal C.
 \end{cases}
\]
Using the fact that $V\in\mathcal A$, $\psi\in H_0^1(\Omega)$
and $0\le\eta\le1$ on $\overline{B_{H+1}^k(0)}$,
we then obtain from \eqref{admissible} that
$\widehat V\in\mathcal A$.

Since $\widehat V=0$ in $\mathcal C_0$ and $F(0)=0$,
we deduce from \eqref{defineW} and \eqref{center} that
\begin{equation}\label{centerloss}
 \begin{aligned}
 &\int_{\mathcal C_0}
 \bigl[\tfrac12|\nabla\widehat V|^2+W(\widehat V)
 -\tfrac12|\nabla V|^2-W(V)\bigr]\,dx\,dy\\
 &\quad=-\int_{\mathcal C_0}
 \bigl[\tfrac12|\nabla V|^2-F(V)\bigr]\,dx\,dy
\le-c\omega_kH^k.
 \end{aligned}
\end{equation}
Set $\xi=\nabla V$, $\zeta=(0,V\nabla_y\eta)$
and $\rho=1-\eta^2>0$ on $\mathcal C_1$.
We then calculate that
\begin{equation}\label{square}
 \tfrac12|\eta\xi+\zeta|^2-\tfrac12|\xi|^2
 =-\frac\rho2\Bigl|\xi-\frac\eta\rho\zeta\Bigr|^2
 +\frac{|\zeta|^2}{2\rho}
 \le\frac{|\zeta|^2}{2\rho}.
\end{equation}
It follows from \eqref{eta} that
for any $y\in\R^k$ satisfying $H<|y|<H+1$, 
\begin{equation}\label{etagrad}
 \nabla_y\eta(y)
 =\frac\pi2\cos\!\Bigl[\frac\pi2(|y|-H)\Bigr]\frac{y}{|y|},
 \ \ \frac{|\nabla_y\eta(y)|^2}{1-\eta(y)^2}
 =\frac{\pi^2}{4}.
\end{equation}
Since $0\le\eta V\le V\le1$ in $\mathcal C_1$
and $F$ is increasing on $[0,1]$ with $F(0)=0$,
we derive from \eqref{defineW}, \eqref{square}
and \eqref{etagrad} that
\begin{gather}
 \begin{aligned}
 \tfrac12|\nabla(\eta V)|^2-\tfrac12|\nabla V|^2
 &\le\frac{V^2|\nabla_y\eta|^2}{2(1-\eta^2)}=\frac{\pi^2}{8}V^2\le\frac{\pi^2}{8}
 \,\ \ \text{in}\ \ \mathcal C_1,
 \end{aligned}\label{gradcost}\\
 \begin{aligned}
 W(\eta V)-W(V)
 &=F(V)-F(\eta V)
 \le F(V)\le F(1)
 \,\ \ \text{in}\ \ \mathcal C_1.
 \end{aligned}\label{potentialcost}
\end{gather}
Integrating \eqref{gradcost} and \eqref{potentialcost}
over $\mathcal C_1$,
we then obtain from \eqref{constants}, \eqref{channel}
and \eqref{width} that
\begin{equation}\label{shellcost}
 \int_{\mathcal C_1}
 \bigl[\tfrac12|\nabla(\eta V)|^2-\tfrac12|\nabla V|^2
 +W(\eta V)-W(V)\bigr]\,dx\,dy
 \le K\omega_k\bigl[(H+1)^k-H^k\bigr].
\end{equation}
Since $V,\widehat V\in\mathcal A$ and
$\widehat V=V$ in $\Omega\setminus\mathcal C$,
we conclude from \eqref{J}, \eqref{coercivity},
\eqref{centerloss} and \eqref{shellcost} that
\begin{equation}\label{Jdiff}
 J(\widehat V)-J(V)
 \le\omega_kH^k
 \Bigl\{-c+K\Bigl[\Bigl(1+\frac1H\Bigr)^k-1\Bigr]\Bigr\}.
\end{equation}

We now prove that $J(\widehat V)<J(V)$.
Since $H>2k$ and $\binom{k}{j}\le k^j$ for each integer $j$ satisfying $1\le j\le k$,
the binomial formula gives that
\begin{equation}\label{ratio}
 \Bigl(1+\frac1H\Bigr)^k-1
 \le\sum_{j=1}^k\Bigl(\frac{k}{H}\Bigr)^j
 <\frac{k/H}{1-k/H}<\frac{2k}{H}.
\end{equation}
It follows from \eqref{constants} that
\begin{equation}\label{Hbound}
 \frac{2kK}{H}=\frac{cK}{c+2K}<\frac c2.
\end{equation}
We therefore deduce from \eqref{Jdiff}, \eqref{ratio}
and \eqref{Hbound} that
\begin{equation}\label{Jdecrease}
 J(\widehat V)-J(V)<-\frac c2\omega_kH^k<0.
\end{equation}
This however contradicts \eqref{minimum}, which completes the proof of
Lemma~\ref{separation}.
\end{proof}

\begin{proof}[Proof of Theorem~\ref{main}]
For any $N\ge2$, let $R_0=R_0(N)>0$ be defined by
\eqref{radius}.
For any $R\ge R_0$, set $d=R+L/2$ and
$\Omega=\Omega_{R,d}$.
It follows from Proposition~\ref{upper} and Lemma~\ref{minimizer}
that there exist positive bounded solutions $U,V$
of \eqref{problem}
satisfying $0<U,V<1$ and $U\ge Q$ in $\Omega$.
Furthermore, we deduce from Lemma~\ref{separation} that $U\ne V$. 
This therefore completes the proof of Theorem~\ref{main}.
\end{proof}

\begin{proof}[Proof of Corollary~\ref{scale}]
For any $N\ge2$, let $R_0=R_0(N)>0$ be as in
Theorem~\ref{main}.
For any $R\ge R_0$, set $d=R+L/2$.
It follows from Theorem~\ref{main} that \eqref{problem}
with $\Omega=\Omega_{R,d}$ admits at least two distinct
positive bounded solutions.
Since $N\ge2$ and $d>R>0$, we deduce from \eqref{domain}
that $\Omega_{R,d}$ is connected and has a uniformly
$C^{2,\gamma}$ boundary given by
$\partial\Omega_{R,d}
=\partial B_R(de_1)\cup\partial B_R(-de_1)$.
Using the conditions on $f$ in \eqref{monostable}
and the fact that $t\Omega_{R,d}=\Omega_{tR,td}$ for any $t>0$,
we then deduce from \cite[Theorem~1.2]{BG2026} that
there exists $t_0=t_0(N,R)>1$ such that \eqref{problem}
with $\Omega=\Omega_{tR,td}$ admits a unique positive bounded
solution for any $t\ge t_0$.
This completes the proof of Corollary~\ref{scale}.
\end{proof}

\begin{proof}[Proof of Corollary~\ref{multiballs}]
For any $N\ge2$, $m\ge2$ and $R\ge R_0(N)$,
set $d=R+L/2$.
Since $\Omega_m\subset\Omega_{R,d}$ and $|x|\ge h$
for any $(x,y)\in\R^N\setminus\Omega_m$,
we deduce from \eqref{Q} and \eqref{Qsub} that $Q$
is a weak subsolution of \eqref{problem} on $\Omega_m$
and $Q=0$ on $\partial\Omega_m$.
Define $\mathcal X_m,\mathcal A_m$ and $J_m$ by
\eqref{admissible} and \eqref{J},
with $\Omega$ replaced by $\Omega_m$.
Since $\Omega_m$ is connected, $\partial\Omega_m$ is smooth
and $\R^N\setminus\Omega_m$ is compact,
we can repeat the constructions
in the proofs of Proposition~\ref{upper} and
Lemma~\ref{minimizer}, taking $S>(2m-3)d+R+1$
in the iteration on $\Omega_m\cap B_S(0)$.
In these constructions, we replace $D_T$ by
$\Omega_m\cap B_T(0)$ with $T>(2m-3)d+R$.
We thus obtain positive bounded solutions $U,V$
of \eqref{problem} on $\Omega_m$ satisfying $0<U,V<1$
and $Q\le U$ in $\Omega_m$, where $V$ is a global minimizer
of $J_m$ on $\mathcal A_m$.

For each integer $j$ satisfying $3\le j\le m$,
since $(2j-3)d-R>d$ and $g(y)<d$ for $|y|\le H+1$,
we deduce from \eqref{channel} that
\[
 \overline{B_R\bigl((2j-3)de_1\bigr)}
 \cap\overline{\mathcal C}=\varnothing.
\]
On the contrary, 
suppose $V\ge Q$ in $\Omega_m$. The construction of $\widehat V$
in the proof of Lemma~\ref{separation} implies that $\widehat V\in\mathcal A_m$,
since $\widehat V=V$ on
$\partial B_R\bigl((2j-3)de_1\bigr)$ for each integer $j$
satisfying $3\le j\le m$.
Repeating the estimates \eqref{centerloss}--\eqref{Jdecrease}
with $J_m$ in place of $J$, we then obtain that
$J_m(\widehat V)<J_m(V)$,
which contradicts the fact that $V$ is a global minimizer
of $J_m$ on $\mathcal A_m$.
Thus $0<V<Q\le U$ at some point of $\Omega_m$, and hence $U\ne V$.
Since the constants in \eqref{constants} and \eqref{radius}
are independent of $m$, the same threshold $R_0(N)$ applies.
This completes the proof of Corollary~\ref{multiballs}.
\end{proof}

\noindent
\textbf{Data Availability}: No data were used for the research described in the article.

\noindent
\textbf{Declarations}

\noindent
\textbf{Conflict of interest}: The author declares no conflict of interest.

\noindent
\textbf{Declaration of generative AI and AI-assisted technologies in the writing process:} During the preparation of
this work, the author(s) used ChatGPT-6.1 Sol to assist with calculations, the review of mathematical arguments
and calculations, and language editing, including grammar and spelling corrections. After using this tool, the
author(s) reviewed and edited the content as needed and take full responsibility for the content of the published
article.

\end{document}